\documentclass{amsart}

\usepackage{amssymb}
\usepackage{eucal}
\usepackage{color}
\usepackage{arydshln}
\usepackage{verbatim}

\usepackage{multirow,bigdelim}
\usepackage{amsfonts}
\usepackage{dsfont}
\usepackage{amsmath}
\usepackage{mathrsfs}
\usepackage{todonotes}
\usepackage{hyperref}
\usepackage{multimedia}
\usepackage{graphicx}
\usepackage{indentfirst}
\usepackage{bm}
\usepackage{amsthm}
\usepackage{mathrsfs}
\usepackage{latexsym}
\usepackage{amsmath}
\usepackage{amssymb}
\usepackage{microtype}
\usepackage{relsize}
\usepackage{hyperref}
\usepackage{tikz-cd}
\usepackage[backend=biber,style=numeric,autocite=superscript]{biblatex}
\allowdisplaybreaks[4]

\numberwithin{equation}{subsection}

\DeclareSymbolFont{SY}{U}{psy}{m}{n}
\DeclareMathSymbol{\emptyset}{\mathord}{SY}{'306}

\theoremstyle{plain}

\newtheorem{theorem}{Theorem}[section]
\newtheorem{corollary}[theorem]{Corollary}
\newtheorem{lemma}[theorem]{Lemma}

\theoremstyle{definition}
\newtheorem{definition}[theorem]{Definition}
\newtheorem{remark}[theorem]{Remark}
\newtheorem{example}[theorem]{Example}

\numberwithin{equation}{section}

\theoremstyle{plain}

\makeatletter
\@namedef{subjclassname@2020}{\textup{2020} Mathematics Subject Classification}
\makeatother
\begin{document}
	
	\title[Invariant Subspaces for Perturbed Subnormal Operators and Their Square Roots]{Invariant Subspaces for Perturbed Subnormal Operators and Their Square Roots}

	\author{ KUI JI, CHUNLAN JIANG, AND ZHENYUE WANG }
	
	\thanks{}
	

	\curraddr[ ]{School of Mathematical Sciences, Hebei Normal University,
		Shijiazhuang, Hebei 050024, China}

	\email[K. Ji]{jikui@hebtu.edu.cn} 
	\email[C. L. Jiang]{cljiang@hebtu.edu.cn}
	\email[Z. Y. Wang]{wangzhenyuemath@126.com}

\begin{abstract}
	Let \(T\) be a bounded operator on a separable infinite-dimensional complex Hilbert space, and let \(f\) be a nonconstant holomorphic function on a connected open neighborhood of \(\sigma(T)\). We prove that \(T\) is intransitive whenever
	$
	f(T)=A+J,
$
	where \(A\) is subnormal and \(J\) is trace class. Taking \(f(z)=z\) recovers the theorem of Guo, Jiang, Wang, and Zhu. Taking \(f(z)=z^{2}\) gives an affirmative answer to Halmos's square-root question whenever \(T^{2}\) is a trace-class perturbation of a subnormal operator. We exhibit an operator whose square is subnormal although the operator itself is not similar to any trace-class perturbation of a subnormal operator. For an invertible operator \(T=A+J\), applying the theorem to \(T^{-1}\) with \(f(z)=1/z\) shows that \(T^{-1}\) has a nontrivial closed invariant subspace. This yields an affirmative answer to Halmos's third problem for invertible trace-class perturbations of subnormal operators. We also deduce an invariant subspace criterion for Hilbert--Schmidt perturbations of subnormal operators.
\end{abstract}
	
	\maketitle
	

\section{Introduction}Let $\mathcal{H}$ be a separable infinite-dimensional complex Hilbert space, and let $B(\mathcal{H})$ denote the algebra of all bounded linear operators on $\mathcal{H}$. An operator $T\in B(\mathcal{H})$ is called \textbf{intransitive} if it possesses a nontrivial closed invariant subspace; that is, there exists a closed subspace $M$ with $M\neq\{0\}$ and $M\neq\mathcal{H}$ such that $TM\subseteq M$. The invariant subspace problem stands as one of the most central and enduring challenges in the operator theory of Hilbert spaces. Halmos highlighted its significance by listing it among the key open problems in his celebrated paper ``Ten Problems in Hilbert Space'' \cite{Halmos1970TenProblems}, thereby catalyzing a sustained line of research devoted to establishing the existence of invariant subspaces for specific classes of operators.

Among the ten problems posed by Halmos, the third is particularly noteworthy: it asks whether the inverse of an invertible intransitive operator must necessarily be intransitive \cite{Halmos1970TenProblems}. If $M$ is a nontrivial closed invariant subspace of an operator $T$, then $TM\subseteq M$ if and only if $T^{*}M^{\perp}\subseteq M^{\perp}$. Consequently, the restriction $T|_{M}$ and the compression $T^{*}|_{M^{\perp}}$ become natural and important objects of study. However, even if $T$ is invertible, the restriction of $T$ to its invariant subspace $M$ does not necessarily map $M$ onto $M$; hence, $M$ need not be invariant under $T^{-1}$. This subtlety constitutes the primary difficulty of the ``inverse problem''.

In the context of concrete classes of operators, the perturbation theory of subnormal operators has witnessed a significant breakthrough. A profound result established in \cite{guo2026invariant} demonstrates that if an operator admits a decomposition $T=A+J$, where $A$ is subnormal and $J$ belongs to the trace-class operator ideal $C_{1}(\mathcal{H})$, then $T$ is necessarily intransitive \cite[Theorem~1.3]{guo2026invariant}. As the restriction of a normal operator to an invariant subspace, a subnormal operator possesses a structure far richer and more subtle than that of a normal operator. Indeed, Brown established as early as the 1970s that subnormal operators inherently possess invariant subspaces \cite{Brown1978Subnormal}. A trace-class perturbation, while preserving the essential spectral properties of an operator, is sufficiently strong to alter its fine structure substantially. This result serves as a critical link between the theory of subnormal operators and the invariant subspace problem, naturally motivating further inquiry.

Building upon these developments, the present paper aims to extend the criterion for intransitivity from the operator itself to its analytic functional calculus. Our main result is stated as follows.

\medskip
\noindent
\textbf{Theorem A (Theorem~\ref{dingli}).}	
Let \(T\in\mathcal B(\mathcal H)\), let \(\Omega\subset\mathbb C\) be a connected open set containing \(\sigma(T)\), and let \(f\in\mathcal H(\Omega)\) be nonconstant. If there exist a subnormal operator \(A\) and a trace-class operator \(J\) such that
\[
f(T)=A+J,
\]
then \(T\) is intransitive.
\medskip

Furthermore, Example \ref{lizi} demonstrates the existence of an operator $T\in\mathcal{B}(\mathcal{H})$ such that $T$ itself is not the sum of a subnormal operator and a trace-class operator, whereas $T^{2}$ admits such a decomposition. Consequently, the result obtained here represents a substantial generalization of \cite{guo2026invariant}, rather than a mere formal extension.

Lomonosov's theorem motivates the search for nonzero compact operators
in the commutant of \(T\) as a way to obtain invariant subspaces.
The full commutant can be difficult to describe, and there is no
a priori guarantee that it contains a nonzero compact operator.
We focus on the commutative subalgebra of the commutant given by
the holomorphic functional calculus of \(T\). We assume that
\(f(T)=A+J\) for some nonconstant function \(f\) holomorphic on a
connected open neighborhood of \(\sigma(T)\), where \(A\) is
subnormal and \(J\) is a trace-class operator. Using local spectral
theory and Lemma~\ref{lem:holomorphic-image}, we transfer spectral
information from \(f(T)^*\) to \(T^*\) and thereby obtain a
nontrivial closed invariant subspace for \(T\). This strategy is driven by two main considerations. First, the operators $f(T)$ can be analyzed within the existing theoretical framework of \cite{guo2026invariant} regarding trace-class perturbations of subnormal operators, allowing us to leverage its core arguments. Second, by utilizing Tolsa's celebrated result on the relationship between analytic capacity and spectral measure, combined with the localized spectral theory developed by Eschmeier and Prunaru \cite{eschmeier2002invariant}, we can transfer the ``thickness'' information regarding the $B^{*}$-localizable spectrum—arising in subnormal operator perturbations—to the adjoint $T^{*}$.

We demonstrate that this strategy is indeed viable. Crucially, we establish Lemma \ref{lem:holomorphic-image}, which acts as a pivotal hinge: if a compact set $L$ satisfies $R(L)=C(L)$, then for any non-constant analytic function $f$, it follows that $R(f(L))=C(f(L))$. This lemma allows us to bridge the existence of invariant subspaces between the operator $T$ and its analytic functional calculus $f(T)$, thereby effectively transplanting the spectral ``thickness'' arguments from \cite{guo2026invariant} back to the spectral analysis of the original operator $T$.

As a by-product of our main results, we also provide two partial answers to Halmos's third problem:

\medskip
\noindent
\textbf{Halmos's square-root question (Corollary \ref{tuilun2}).}
	Let $T\in\mathcal B(\mathcal H)$. If there exist a subnormal operator $A$ and a trace-class operator $J$ such that
$
T^2 = A + J
$,
then $T$ is intransitive.

\medskip
\noindent
\textbf{Halmos's original inverse question (Corollary \ref{tuilun3}).}
	Let $T\in\mathcal B(\mathcal H)$ be invertible. If $T=A+J$ for
some subnormal operator $A$ and some trace-class operator $J$,
then $T^{-1}$ has a nontrivial closed invariant subspace.
\medskip

The paper is organized as follows. Section~2 collects some preliminary lemmas and preparatory material needed for the proof of the main results. In Section~3 we prove the main theorem and derive its corollaries.

	\section{Preliminaries}

\begin{definition}\cite{Schnaubelt2025SpectralTheory}
		Let \(\mathcal{H}\) be a separable complex Hilbert space. We denote by
	\(\mathcal K(\mathcal{H})\) the ideal of compact operators on \(\mathcal{H}\). An operator
	is compact if the image of the closed unit ball has compact closure.
	
\end{definition}
	\begin{definition}\cite{Simon2005TraceIdeals}
			For \(K\in\mathcal K(\mathcal{H})\), the singular values \(s_n(K)\) are the
	positive eigenvalues of \(|K|=(K^*K)^{1/2}\), listed in nonincreasing
	order with multiplicity, with zeros appended when \(K\) has finite rank.
	For \(1\leq p<\infty\), the Schatten class is given by
	\[
	\mathcal C_p(\mathcal{H})
	=\left\{K\in\mathcal K(\mathcal{H}):
	\sum_{n=1}^{\infty}s_n(K)^p<\infty\right\}.
	\]
	The cases \(p=1\) and \(p=2\) give the trace class and the
	Hilbert--Schmidt class, respectively.

		\end{definition}

	An operator on \(\mathcal{H}\) is trace class if and only if it is the product
	of two Hilbert--Schmidt operators \cite[Proposition~18.8, p.~88]{Conway2000OperatorTheory}.
	If \(A\colon \mathcal{H}_1\to \mathcal{H}_2\) is Hilbert--Schmidt, then for any orthonormal basis \((e_n)\) of \(\mathcal{H}_1\),
	\[
	\|A\|_2^2
	=\operatorname{tr}(A^*A)
	=\sum_n\langle A^*A e_n,e_n\rangle
	=\sum_n\|Ae_n\|^2.
	\]
	We take the inner product to be linear in its first argument and use
	\(u\otimes v\) to denote the rank-one operator
	\(x\mapsto\langle x,v\rangle u\) for nonzero vectors \(u\) and \(v\).
\begin{definition}	\cite{Schnaubelt2025SpectralTheory}
		An operator \(A\in\mathcal B(\mathcal{H})\) is Fredholm if its range is closed
	and both its kernel and its cokernel are finite-dimensional.

	Since \((\operatorname{ran}A)^\perp=\ker A^*\), its index is
	\[
	\operatorname{ind}A
	=\dim\ker A-\operatorname{codim}\operatorname{ran}A
	=\dim\ker A-\dim\ker A^*.
	\]
\end{definition}

	We use the Fredholm essential spectrum
 and write
	\(\rho_{\mathrm F}(T)\) for its complement. Thus
	\[
	\rho_{\mathrm F}(T)
	=\{\lambda\in\mathbb C:T-\lambda I\text{ is Fredholm}\},
	\qquad
	\sigma_e(T)=\mathbb C\setminus\rho_{\mathrm F}(T).
	\]
	If \(A\) is Fredholm and \(K\) is compact, then \(A+K\) is Fredholm
	and \(\operatorname{ind}(A+K)=\operatorname{ind}A\).
	In particular, \(I+K\) is Fredholm of index zero. Compact perturbations
	also preserve the essential spectrum, so that
	\[
	\sigma_e(T+K)=\sigma_e(T),
	\qquad T\in\mathcal B(\mathcal{H}),\quad K\in\mathcal K(\mathcal{H}).
	\]
	
		\begin{definition}	\cite{Vasilescu2009}
	 \(S\in\mathcal B(\mathcal H)\) is called \emph{subnormal}
	if there exist a Hilbert space \(\widetilde{\mathcal H}\)
	containing \(\mathcal H\) as a closed subspace and a normal
	operator \(N\in\mathcal B(\widetilde{\mathcal H})\) such that
	\[
	N\mathcal H\subseteq\mathcal H,
	\qquad
	N|_{\mathcal H}=S.
	\]
	Such an operator \(N\) is called a \emph{normal extension} of \(S\).
		\end{definition}
	
	\begin{definition}\cite{Olin1976}
		The extension \(N\) is called \emph{minimal} if the smallest closed
		subspace of \(\widetilde{\mathcal H}\) that contains \(\mathcal H\)
		and reduces \(N\) is \(\widetilde{\mathcal H}\) itself.
		Equivalently,
		\[
		\widetilde{\mathcal H}
		=\overline{\operatorname{span}}
		\bigl\{(N^*)^k x : x\in\mathcal H,\ k=0,1,2,\ldots\bigr\}.
		\]
			\end{definition}

	\begin{definition}\cite{GrivauxMatheron2022}
	Let \(X\) be a complex Banach space. If $U\in\mathcal B(X)$, the localizable spectrum $\sigma_{\mathrm{loc}}(U)$ of $U$ is the closed subset of $\mathbb C$ defined as
		\[
		\sigma_{\mathrm{loc}}(U):=\{\lambda\in\mathbb C:\mathcal X_U(\overline{V})\neq\{0\}\text{ for every open neighborhood }V\text{ of }\lambda\}.
		\]For a closed set \(F\subseteq\mathbb C\),
		a vector  $x$  belongs to  $\mathcal X_U(F)$ if there is a holomorphic solution of  $(U - z)f(z) = x$  globally defined on  $\mathbb C \setminus F$.

	\end{definition}
	
	\begin{definition}
		Let \(X\) be a complex Banach space and let \(U\in\mathcal B(X)\).
	We write \(\lambda\in K(U)\) if, for every \(r>0\), 
		there exist a nonzero vector \(x_r\in X\) and a holomorphic function
		\[
		f_r:\mathbb C\setminus\overline{D(\lambda,r)}\longrightarrow X
		\]
		such that
		\[
		(U-zI)f_r(z)=x_r,
		\qquad z\in\mathbb C\setminus\overline{D(\lambda,r)}.
		\]
	\end{definition}
	\begin{remark}
		We now prove that $\sigma_{\mathrm{loc}}(U)=K(U)$.

Suppose that $\lambda\in\sigma_{\mathrm{loc}}(U)$.
Let $r>0$ be arbitrary. Then
$\mathcal X_U(\overline{D(\lambda,r)})\neq\{0\}$.
Thus there exist a nonzero vector $x_r$ and a holomorphic function
\[
f_r\colon \mathbb C\setminus\overline{D(\lambda,r)}\to X
\]
such that
\[
(U-z)f_r(z)=x_r,\qquad z\in\mathbb C\setminus\overline{D(\lambda,r)}.
\]
Hence $\lambda\in K(U)$.

Conversely, suppose that $\lambda\in K(U)$, and let $V$ be an arbitrary
open neighborhood of $\lambda$. Since $\lambda\in V$ and $V$ is open,
there exists $\rho>0$ such that $D(\lambda,\rho)\subset V$.
Taking $r=\dfrac{\rho}{2}$, we obtain
\[
\overline{D(\lambda,r)}\subset D(\lambda,\rho)\subset V\subset\overline V,
\]
and hence
\[
\mathbb C\setminus\overline V\subset \mathbb C\setminus\overline{D(\lambda,r)}.
\]
Since $\lambda\in K(U)$, there exist a nonzero vector $x_r$ and a
holomorphic function $f_r$ such that
\[
(U-z)f_r(z)=x_r,\qquad z\in\mathbb C\setminus\overline{D(\lambda,r)}.
\]
Set $g_V\triangleq f_r\big|_{\mathbb C\setminus\overline V}$.
Then $g_V$ is holomorphic on $\mathbb C\setminus\overline V$, and
\[
(U-z)g_V(z)=(U-z)f_r(z)=x_r,\qquad z\in\mathbb C\setminus\overline V.
\]
It follows that $x_r\in\mathcal X_U(\overline V)$, so
$\mathcal X_U(\overline V)\neq\{0\}$.
Therefore $\lambda\in\sigma_{\mathrm{loc}}(U)$.
We conclude that $\sigma_{\mathrm{loc}}(U)=K(U)$.
		\end{remark}

	\begin{definition}{\cite{Aiena2005}}
	Let \(X\) be a complex Banach space, let \(A\in\mathcal B(X)\),
	and fix \(\lambda_0\in\mathbb C\).
		Suppose that for every open disk centered at \(\lambda_0\), say \(D\),
		the identity
		\[
	(A-zI)f(z)=0 \qquad (z\in D)
		\]
		forces every holomorphic solution \(f\colon D\to X\) to vanish identically.
		In this case, \(A\) is said to have the single-valued extension property (SVEP) at \(\lambda_0\).
		If \(A\) has this property at every \(\lambda_0\in\mathbb C\),
		then \(A\) is said to have the single-valued extension property.
	\end{definition}
	
	\begin{definition}\cite{Tolsa2014}
		Let \(E\subset\mathbb C\) be compact and write \(\widehat{\mathbb C}=\mathbb C\cup\{\infty\}\). The quantity
		\[
		\gamma(E)=
		\sup\left\{
		|f'(\infty)|:
		f\in H^\infty(\widehat{\mathbb C}\setminus E),\
		f(\infty)=0,\
		\|f\|_\infty\le 1
		\right\}
		\]
		is called the analytic capacity of \(E\). Here \(H^\infty(\widehat{\mathbb C}\setminus E)\) denotes the space of bounded holomorphic functions on this open set. Under the normalization \(f(\infty)=0\), we have
		\[
		f'(\infty)=\lim_{z\to\infty}z f(z).
		\]
	\end{definition}
	
\begin{lemma}\cite{Tolsa2006}\label{lem:analytic-capacity-diameter}
	Let \(E\) be a nonempty compact subset of \(\mathbb C\), and let
	\(\gamma(E)\) denote its analytic capacity. Then
	\(\gamma(E)\leq \operatorname{diam}(E)\).
	If, in addition, \(E\) is connected, then
	\[
	\frac{1}{4}\operatorname{diam}(E)
	\leq \gamma(E)
	\leq \operatorname{diam}(E).
	\]
\end{lemma}
	
	\begin{definition}{\cite{GrivauxMatheron2022}}\label{dingyi,thick}
		A compact set \(E\subset\mathbb C\) is called \emph{thick} if
		there is a nonempty bounded open set \(\Omega\subset\mathbb C\)
		such that
		\[
		\sup_{z\in\Omega}|f(z)|
		=\sup_{z\in E\cap\Omega}|f(z)|
		\qquad \text{for every } f\in H^\infty(\Omega).
		\]
	\end{definition}
		For a compact set \(K\subset\mathbb C\), \(R(K)\) denotes the uniform closure of the rational functions with all poles outside \(K\), restricted to \(K\).
	
	\begin{definition}\cite{Prunaru1994}
		A subset $S$ of a bounded open set $G$ in $\mathbb C$ is said to be dominating in $G$ if
		\[
		\sup_{z\in S}|f(z)|=\sup_{z\in G}|f(z)|,
		\qquad f\in H^\infty(G).
		\]
		\end{definition}
	\begin{lemma}\cite{Prunaru1994}\label{2.2b}
		Let $E\subset\mathbb C$ be a compact set such that $R(E)\neq C(E)$. Then there exists a compact set $L$ containing $E$ with $\operatorname{int}L\neq\emptyset$ such that $E\cap\operatorname{int}L$ is dominating in $\operatorname{int}L$.
		\end{lemma}
\begin{lemma}\label{yinli1}
	Let \(E\subset\mathbb C\) be compact. If \(R(E)\ne C(E)\),
	then \(E\) is thick.
\end{lemma}
\begin{proof}
		By Lemma \ref{2.2b}, there exists a compact
	set \(L\supseteq E\) with nonempty interior such that
	\(E\cap\operatorname{int}L\) is dominating in \(\operatorname{int}L\).
	Set \(\Lambda=\operatorname{int}L\). Since \(L\) is compact,
	\(\Lambda\) is a nonempty bounded open set. By the definition of
	a dominating set, we have
	\[
	\sup_{z\in E\cap\Lambda}|f(z)|
	=\sup_{z\in\Lambda}|f(z)|
	\qquad \text{for every } f\in H^\infty(\Lambda).
	\]
	Thus \(E\) is a thick set.
\end{proof}
	
		\begin{lemma}\cite{HonaryMoradi2008}\label{yinli3}
		Let \(K_n\subset\mathbb C\) be compact sets such that, for every \(n\), \(R(K_n)=C(K_n)\). If \(K=\bigcup_{n=1}^{\infty}K_n\) is compact, then \(R(K)=C(K)\).
	\end{lemma}
	
\begin{lemma}\cite{eschmeier2002invariant}\label{yinli2}
		Let $X$ be a complex Banach space and let $U\in\mathcal B(X)$. If the localizable spectrum $\sigma_{\mathrm{loc}}(U)$ is thick, then there exists a closed subspace $M$ such that
		\[
		\{0\}\subsetneq M\subsetneq X,\qquad UM\subseteq M.
		\]
	\end{lemma}
	
	\begin{lemma}{\cite{Yoo2016}}\label{yinli4}
	Let \(X\) be a complex Banach space, and let \(U\in\mathcal B(X)\)
		have the single-valued extension property. Suppose that \(\Omega\)
		is a connected open neighborhood of \(\sigma(U)\) and that
		\(f\colon\Omega\to\mathbb C\) is holomorphic and nonconstant. Then
		\[
		\sigma_{\mathrm{loc}}\bigl(f(U)\bigr)
		=f\bigl(\sigma_{\mathrm{loc}}(U)\bigr).
		\]
	\end{lemma}

		\section{Main Results}
	Throughout this section, \(\mathcal H\) denotes a separable infinite-dimensional complex Hilbert space.

	\begin{lemma}\label{lem:holomorphic-image}
		Let \(L\subset\Omega\) be a compact set, and let \(f\) be a nonconstant holomorphic function on a connected open set \(\Omega\). If \(R(L)=C(L)\), then
		\[
		R(f(L))=C(f(L)).
		\]
	\end{lemma}
	
	\begin{proof}
	First observe that \(R(K)=C(K)\) for every compact set \(K\subseteq L\).
	Indeed, by the Tietze extension theorem, every \(h\in C(K)\) extends
	to a function \(H\in C(L)\). Since \(R(L)=C(L)\), there are rational
	functions with poles off \(L\) that converge uniformly to \(H\) on \(L\).
	Their restrictions to \(K\) converge uniformly to \(h\), and their poles
	also lie outside \(K\).
		
		Let \(K\subset L\) be compact, and suppose that \(f\) is univalent on some open set \(U\) containing \(K\). We show that
		\[
		R(f(K))=C(f(K)).
		\]
		Let \(h\in C(f(K))\). Since \(h\circ f\in C(K)=R(K)\), for every
		\(\varepsilon>0\) there exists a rational function \(r\) with all
		its poles outside \(K\) such that
		\[
		\sup_{z\in K}\bigl|h(f(z))-r(z)\bigr|<\frac{\varepsilon}{2}.
		\]
		Since \(f|_U\) has a holomorphic inverse and \(r\) is holomorphic on a neighborhood of \(K\) (all its poles lie outside \(K\)), the function
		\[
		w\longmapsto r\bigl((f|_U)^{-1}(w)\bigr)
		\]
		is holomorphic on a neighborhood of \(f(K)\).
		
		By Runge's rational approximation theorem~\cite[Theorem~13.6, p.~270]{Rudin1987}, there exists a rational function \(s\) with all its poles outside \(f(K)\) such that
		\[
		\sup_{w\in f(K)}\Bigl|s(w)-r\bigl((f|_U)^{-1}(w)\bigr)\Bigr|<\frac{\varepsilon}{2}.
		\]
		It follows that
		\[
		\sup_{w\in f(K)}|s(w)-h(w)|<\varepsilon.
		\]
		Hence \(R(f(K))=C(f(K))\). If \(K\) is a singleton, then \(f(K)\) is also a singleton, and \(R(f(K))=C(f(K))\) holds trivially.
		
		Since \(f\) is nonconstant, \(f'\not\equiv0\), so \(f'\) has only finitely many zeros in \(L\). Every other point of \(L\) has an open neighborhood on which \(f\) is univalent. Cover these noncritical points by countably many open disks, choosing each disk so that its closure lies in the corresponding neighborhood of univalence. Intersecting \(L\) with the closures of these disks and including each critical point as a singleton, we obtain
		\[
		L=\bigcup_{i=1}^\infty K_i,
		\]
		where each \(K_i\) is compact and either satisfies the univalence condition above or is a singleton. Thus
		\[
		f(L)=\bigcup_{i=1}^\infty f(K_i).
		\]
		By the preceding argument, \(R(f(K_i))=C(f(K_i))\) for every \(i\). Lemma~\ref{yinli3} now gives
		\[
		R(f(L))=C(f(L)).
		\]
	\end{proof}
	
		\begin{theorem}\label{dingli}
		Let \(T\in\mathcal B(\mathcal H)\), let \(\Omega\subset\mathbb C\) be a connected open set containing \(\sigma(T)\), and let \(f\in\mathcal H(\Omega)\) be nonconstant. If there exist a subnormal operator \(A\) and a trace-class operator \(J\) such that
		\[
		f(T)=A+J,
		\]
		then \(T\) is intransitive.
	\end{theorem}
	
\begin{proof}
	Set \(B=f(T)=A+J\). By the properties of the holomorphic functional calculus, \(TB=BT\). If either \(\sigma_p(T)\) or \(\sigma_p(T^*)\) is nonempty, then \(T\) has a nontrivial closed invariant subspace. Hence we may assume that
	\[
	\sigma_p(T)=\sigma_p(T^*)=\varnothing.
	\]
	\textbf{Claim.} $\sigma_p(B)=\sigma_p(B^*)=\emptyset$.
	
	For \(\mu\in\mathbb C\), we obtain the zeros of \(f-\mu\) are isolated in \(\sigma(T)\). Denote these zeros by \(\lambda_1,\dots,\lambda_k\) and their multiplicities by \(m_1,\dots,m_k\). Then
	\[
	f(z)-\mu
	=g(z)\prod_{j=1}^{k}(z-\lambda_j)^{m_j},
	\]
	where \(g\) is holomorphic on \(\Omega\) and has no zeros on \(\sigma(T)\). By the holomorphic functional calculus, \(g(T)\) is invertible and
	\[
	B-\mu I
	=g(T)\prod_{j=1}^{k}(T-\lambda_j I)^{m_j}.
	\]
	Since \(g(T)\) is invertible, and both \(T-\lambda_j I\) and \(T^*-\overline{\lambda_j}I\) are injective, it follows that \(B-\mu I\) and \(B^*-\overline{\mu}I\) are injective. Moreover, \(\mu\) was arbitrary, so
	\[
	\sigma_p(B)=\sigma_p(B^*)=\varnothing.
	\]
	
	\smallskip
	\noindent\emph{Suppose first that \(A\) is normal.}
	Set \(E=\sigma_e(A)\). Since \(J\) is compact, \(\sigma_e(B)=E\).
	For every \(\lambda\notin E\), the operator \(B-\lambda I\) is
	Fredholm and hence has closed range. Its kernel is trivial, and
	\[
	\bigl(\operatorname{ran}(B-\lambda I)\bigr)^\perp
	=\ker(B^*-\overline\lambda I)=\{0\}.
	\]
	Thus \(B-\lambda I\) is invertible. Since
	\(\sigma_e(B)\subseteq\sigma(B)\), we obtain
	\[
	\sigma(B)=\sigma_e(B)=E.
	\]
	
	If \(E\) is disconnected, choose a nonempty proper subset of \(E\)
	that is both open and closed in \(E\), and let \(P\) be the
	corresponding Riesz projection of \(B\). Then \(P\ne0\) and
	\(P\ne I\). Since \(T\) commutes with \(B\), it commutes with every
	resolvent of \(B\) and hence with \(P\). Thus \(\operatorname{ran}P\)
	is a nontrivial closed \(T\)-invariant subspace.
	
	If \(E=\{\lambda\}\), let \(\pi\) denote the quotient map onto the
	Calkin algebra. The element \(\pi(A-\lambda I)\) is normal and has
	spectrum \(\{0\}\). Its norm therefore equals its spectral radius,
	which is zero. It follows that \(A-\lambda I\) is compact, and so is
	\(B-\lambda I=(A-\lambda I)+J\). Moreover, \(B-\lambda I\ne0\)
	because \(B\) has no eigenvalues. Thus \(T\) commutes with the
	nonzero compact operator \(B-\lambda I\), and Lomonosov's theorem
	\cite[p.~213]{Lomonosov1973} gives a nontrivial closed
	\(T\)-invariant subspace.
	
	It remains in the normal case to consider a connected set \(E\)
	containing at least two points. Choose distinct points \(a,b\in E\). Then, by Lemma~\ref{lem:analytic-capacity-diameter}, we obtain
\[
\gamma(\sigma(A))
\geq \gamma(E)
\geq \frac14\operatorname{diam}(E)
\geq \frac14|a-b|
>0.
\]
	By \cite[Proposition~5.2, p.~44]{guo2026invariant}, \(B=A+J\)
	has a hyperinvariant half-space \(M\). Since \(T\) commutes with
	\(B\), we have \(TM\subseteq M\).
	
	\smallskip
	\noindent\emph{Suppose now that \(A\) is nonnormal.}
	Let \(m_2\) denote planar Lebesgue measure and set
	\[
	F_0=\operatorname{supp}\!\left(m_2|_{\sigma(A)}\right),
	\qquad
	F=F_0^\#=\{\overline z:z\in F_0\}.
	\]
	Since \(A\) is subnormal, \(J\) is trace class, and neither \(B\)
	nor \(B^*\) has an eigenvalue, the argument in
	\cite[proof of Theorem~5.8, (5.12) and~(5.19), pp.~49--50]{guo2026invariant} gives
	\[
	R(F_0)\ne C(F_0),
	\qquad
	F\subseteq\sigma_{\mathrm{loc}}(B^*).
	\]
	
	We show that \(R(F)\ne C(F)\) as well. Choose
	\(h_0\in C(F_0)\setminus R(F_0)\) and define
	\(h(z)=\overline{h_0(\overline z)}\) for \(z\in F\).
	Then \(h\in C(F)\). If \(h\in R(F)\), there exist rational functions
	\(r_n\) with poles off \(F\) that converge uniformly to \(h\) on
	\(F\). The functions \(s_n(w)=\overline{r_n(\overline w)}\) are
	rational with poles off \(F_0\). Since \(w\mapsto\overline w\)
	maps \(F_0\) onto \(F\), we have
	\[
	\begin{aligned}
		\sup_{w\in F_0}|s_n(w)-h_0(w)|
		&=\sup_{w\in F_0}|r_n(\overline w)-h(\overline w)|\\
		&=\sup_{z\in F}|r_n(z)-h(z)|\longrightarrow0.
	\end{aligned}
	\]
	This would give \(h_0\in R(F_0)\), a contradiction. Hence
	\(h\in C(F)\setminus R(F)\).
	
	Let \(L=\sigma_{\mathrm{loc}}(T^*)\), a compact subset of
	\(\sigma(T^*)\). Define \(f^{\#}\) on \(\Omega^{\#}=\{\bar z:z\in\Omega\}\) by
	\[
	f^{\#}(z)=\overline{f(\bar z)}.
	\]
	Clearly \(f^{\#}\) is a nonconstant holomorphic function. By the holomorphic functional calculus, we obtain
	\[
	f^{\#}(T^*)=B^*.
	\]
	Now fix any \(z\in\mathbb C\) and any open disk \(D_z\) centered at \(z\). Suppose that \(u:D_z\to\mathcal H\) is holomorphic and satisfies
	\[
	(T^*-wI)u(w)=0,\qquad w\in D_z.
	\]
	Since
	\[
	\ker(T^*-\lambda I)=\{0\},\qquad \lambda\in\mathbb C,
	\]
	we obtain \(u\equiv0\). Therefore \(T^*\) has SVEP.
	Lemma~\ref{yinli4} gives
	\[
	\sigma_{\mathrm{loc}}(B^*)=f^\#(L).
	\]
	In particular, \(F\subseteq f^\#(L)\).
	
	Suppose that \(R(L)=C(L)\). Applying
	Lemma~\ref{lem:holomorphic-image} to \(L\) and \(f^\#\), we obtain
	\(R(f^\#(L))=C(f^\#(L))\). By the restriction argument at the
	beginning of the proof of that lemma, the same equality holds on
	every compact subset of \(f^\#(L)\). In particular, \(R(F)=C(F)\),
	contradicting \(h\in C(F)\setminus R(F)\).
	We conclude that \(R(L)\ne C(L)\).
	
	By Lemma~\ref{yinli1}, \(L=\sigma_{\mathrm{loc}}(T^*)\) is thick.
	Lemma~\ref{yinli2} therefore gives a nontrivial closed
	\(T^*\)-invariant subspace \(N\). For \(x\in N^\perp\) and \(y\in N\),
	we have \(\langle Tx,y\rangle=\langle x,T^*y\rangle=0\).
	Hence \(N^\perp\) is a nontrivial closed \(T\)-invariant subspace.
\end{proof}
	
		\begin{corollary}\label{tuilun2}
		Let $T\in\mathcal B(\mathcal H)$. If there exist a subnormal operator $A$ and a trace-class operator $J$ such that
		$
		T^2 = A + J
		$,
		then $T$ is intransitive.
	\end{corollary}
	\begin{proof}
		Taking \(f(z)=z^2\) in Theorem~\ref{dingli} yields the desired conclusion.
	\end{proof}
	
Taking $f(z)=1/z$ gives the following consequence for Halmos's
inverse question.

\begin{corollary}\label{tuilun3}
	Let $T\in\mathcal B(\mathcal H)$ be invertible. If $T=A+J$ for
	some subnormal operator $A$ and some trace-class operator $J$,
	then $T^{-1}$ has a nontrivial closed invariant subspace.
\end{corollary}

\begin{proof}
	Let $f(z)=\dfrac{1}{z}$ on $\Omega=\mathbb C\setminus\{0\}$.
	Since $T^{-1}$ is invertible, $\Omega$ is a connected open
	neighborhood of $\sigma(T^{-1})$. Moreover,
	\[
	f(T^{-1})=T=A+J.
	\]
	Applying Theorem~\ref{dingli} to $T^{-1}$ gives the conclusion.
\end{proof}

	\begin{example}\label{lizi}
	 There exists a \(2\times2\) operator matrix \(T\) with all four blocks
	nonzero such that \(T^2=S_1\oplus S_2\) for two nonzero subnormal
	operators \(S_1\) and \(S_2\). The operator \(T\) has a nontrivial
	closed invariant subspace, although it is not similar to any trace-class
	perturbation of a subnormal operator.
	\end{example}
	\begin{proof}
		Let
		\[
		\Lambda
		=\left\{x+iy\in\mathbb C:
		-1<x<1,\quad 0<y<\frac{1-|x|}{4}\right\},
		\]
		and let \(A^2(\Lambda)\) be the Bergman space with respect to area
		measure. Set
		\[
		\mathcal H
		=L^2(\Lambda,\mathrm dA)\ominus\overline{A^2(\Lambda)},
		\]
		where \(\overline{A^2(\Lambda)}\) denotes the space of square-integrable
		antiholomorphic functions on \(\Lambda\). Equip \(\mathcal H\) with
		the following two norms:
		\[
		\mathcal H_1=(\mathcal H,\|\cdot\|_{L^2(\mathrm dA)}),
		\qquad
		\mathcal H_2=(\mathcal H,\|\cdot\|_{L^2(w\,\mathrm dA)}),
		\qquad
		w(z)=2+\operatorname{Re}z.
		\]
		Let \(P\) be the orthogonal projection of \(L^2(\Lambda,\mathrm dA)\)
		onto \(\overline{A^2(\Lambda)}\), and set
		\[
		v=z-Pz,\qquad U=I-2P_v,
		\]
		where \(P_v\) is the orthogonal projection of \(\mathcal H_1\)
		onto \(\mathbb Cv\). Define
		\[
		u(z)=1-z^2,\qquad
		a(z)=u(z)^2,\qquad
		b(z)=u(z)(1-z),\qquad
		c(z)=u(z)z^2(1+z),
		\]
		and write \(M_p\) for multiplication by \(p\). On
		\(\mathcal H_1\oplus\mathcal H_2\), let
		\[
		T=
		\begin{pmatrix}
			UM_aU & UM_b\\
			M_cU & -M_a
		\end{pmatrix}.
		\]

		Since \(1\le w\le 3\) on \(\Lambda\), we have
		\[
		\|f\|_{\mathcal H_1}
		\le \|f\|_{\mathcal H_2}
		\le \sqrt{3}\,\|f\|_{\mathcal H_1},
		\qquad f\in\mathcal H.
		\]
		Thus the identity map
		\[
		J:\mathcal H_2\longrightarrow\mathcal H_1,\qquad Jf=f
		\]
		is bounded and invertible. Moreover, \(v\in\mathcal H\), and
		\(v\ne0\) because the nonconstant coordinate function \(z\) cannot
		agree with an antiholomorphic function on \(\Lambda\). Hence
		\(U=U^*=U^{-1}\) on \(\mathcal H_1\).
		
		For every polynomial \(p\), multiplication by \(p\) preserves
		\(\mathcal H\). Indeed, if \(f\in\mathcal H\) and
		\(h\in A^2(\Lambda)\), then \(ph\in A^2(\Lambda)\), since \(p\)
		is bounded on \(\Lambda\). Therefore,
		\[
		\langle pf,\overline h\rangle_{L^2(\mathrm dA)}
		=\langle f,\overline{ph}\rangle_{L^2(\mathrm dA)}
		=0.
		\]
		Clearly, \(M_p\) acts as a bounded operator on both \(\mathcal{H}_1\) and \(\mathcal{H}_2\). Since \(a,b,c\) are zero-free on \(\Lambda\), it follows that \(M_a,M_b,M_c\) are all injective. Hence all four blocks of \(T\) are nonzero.
		
		Let \(q(z)=(1-z^2)^3\). Since \(u(z)+z^2=1\), we have
		\[
		\begin{aligned}
			a(z)^2+b(z)c(z)
			&=u(z)^4+u(z)^2z^2(1-z^2)\\
			&=u(z)^3\bigl(u(z)+z^2\bigr)\\
			&=u(z)^3\\
			&=q(z).
		\end{aligned}
		\]
	 A direct computation gives
		\[
		T^2
			=
			\begin{pmatrix}
				UM_a^2U+UM_bM_cU & UM_aM_b-UM_bM_a\\
				M_cM_aU-M_aM_cU & M_cM_b+M_a^2
			\end{pmatrix}
			=
			\begin{pmatrix}
				U(M_q|_{\mathcal H_1})U & 0\\
				0 & M_q|_{\mathcal H_2}
			\end{pmatrix}.
		\]
		Since \(M_q\) is normal on both \(L^2(\Lambda,\mathrm dA)\) and \(L^2(\Lambda,w\,\mathrm dA)\), and \(\mathcal{H}\) is \(M_q\)-invariant. Hence
		\(M_q|_{\mathcal H_1}\) and \(M_q|_{\mathcal H_2}\) are subnormal.
		Since \(U\) is unitary on \(\mathcal H_1\) and \(q\) has no zeros
		in \(\Lambda\), both diagonal blocks of \(T^2\) are nonzero and
		subnormal. Thus \(T^2\) is subnormal. By
		Corollary~\ref{tuilun2}, \(T\) has a nontrivial closed invariant
		subspace.
		
		It remains to prove the assertion about similarity. Set
		\(\mathcal E=\mathcal H_1\oplus\mathcal H_1\), and define
		\[
		T_0=
		\begin{pmatrix}
			M_a & M_b\\
			M_c & -M_a
		\end{pmatrix}
		\quad\text{on }\mathcal E.
		\]
		The operator
		\[
		W=U\oplus J:
		\mathcal H_1\oplus\mathcal H_2\longrightarrow\mathcal E
		\]
		is bounded and invertible, and
		\[
		W(f,g)=(Uf,g),\qquad W^{-1}(f,g)=(Uf,g).
		\]
		A direct computation gives \(WTW^{-1}=T_0\).
		
		Suppose that there exists an invertible \(X\in\mathcal B(\mathcal E)\)
		such that
		\[
		XT_0X^{-1}=D+K,
		\]
		where \(D\) is subnormal and \(K\in\mathcal C_1(\mathcal E)\). Let
		\[
		k=\|X\|\,\|X^{-1}\|.
		\]
		Let \(\{x_n\}\) be any sequence of unit vectors in \(\mathcal E\)
		converging weakly to zero, and set \(y_n=Xx_n\). Then
		\(y_n\rightharpoonup0\) and \(\|y_n\|\le\|X\|\).
		Since \(K\) is compact, \(Ky_n\to0\) in norm. It follows that
		\[
		\|T_0x_n\|
		\le \|X^{-1}\|\bigl(\|Dy_n\|+\|Ky_n\|\bigr).
		\]
		As \(\{\|Dy_n\|\}\) is bounded, squaring this estimate gives
		\[
		\|T_0x_n\|^2
		\le \|X^{-1}\|^2\|Dy_n\|^2+o(1).
		\]
	Let
	\[
	R=(D+K)^2-D^2=DK+KD+K^2.
	\]
	Then \(R\) is compact, and we obtain \(Ry_n\xrightarrow{\|\cdot\|}0\). Using
	\((D+K)^2y_n=XT_0^2x_n\), we get
	\[
	D^2y_n=XT_0^2x_n-Ry_n,
	\]
	and hence
	\[
	\|D^2y_n\|\le\|X\|\,\|T_0^2x_n\|+o(1).
	\]
	Since \(D\) is subnormal, \(\|D^*h\|\le\|Dh\|\) for all \(h\in\mathcal E\), and therefore
	\[
	\|Dy_n\|^2
	\le \|y_n\|\,\|D^*Dy_n\|
	\le \|y_n\|\,\|D^2y_n\|.
	\]
	Thus
	\[
	\begin{aligned}
		\|T_0x_n\|^2
		&\le \|X^{-1}\|^2\|y_n\|\,\|D^2y_n\|+o(1)\\
		&\le \|X^{-1}\|^2\|X\|^2\,\|T_0^2x_n\|+o(1).
	\end{aligned}
	\]
	Consequently,
	\[
	\limsup_{n\to\infty}\|T_0x_n\|^2
	\le k^2\limsup_{n\to\infty}\|T_0^2x_n\|.
	\tag{*}
	\]
		Fix \(s\in\Lambda\), and choose \(r_n\downarrow0\) such that
		\(D_n=D(s,r_n)\subset\Lambda\). Set
		\[
		g_n(z)=(z-s)\mathbf1_{D_n}(z),\qquad
		f_n=\frac{g_n}{\|g_n\|_{L^2(\mathrm dA)}}.
		\]
		For every \(h\in A^2(\Lambda)\), the area mean-value property gives
		\[
		\langle g_n,\overline h\rangle_{L^2(\mathrm dA)}
		=\int_{D_n}(z-s)h(z)\,\mathrm dA(z)=0,
		\]
		since \(z\mapsto(z-s)h(z)\) is holomorphic and vanishes at \(s\).
		Thus \(g_n\in\mathcal H_1\). Moreover,
		\[
		\|g_n\|^2
		=\int_{D_n}|z-s|^2\,\mathrm dA(z)
		=2\pi\int_0^{r_n}\rho^3\,\mathrm d\rho
		=\frac{\pi r_n^4}{2}>0.
		\]
		Hence \(f_n\) is a unit vector in \(\mathcal H_1\). For every
		\(h\in\mathcal H_1\), the Cauchy--Schwarz inequality gives
		\[
		|\langle f_n,h\rangle_{\mathcal H_1}|
		\le \|f_n\|_{\mathcal H_1}
		\left(\int_{D_n}|h(z)|^2\,\mathrm dA(z)\right)^{1/2}
		\longrightarrow0.
		\]
		Therefore \(f_n\rightharpoonup0\). Furthermore, for every polynomial
		\(p\),
		\[
		\begin{aligned}
			\|(M_p-p(s)I)f_n\|^2
			&=\int_{D_n}|p(z)-p(s)|^2|f_n(z)|^2\,\mathrm dA(z)\\
			&\le \sup_{z\in D_n}|p(z)-p(s)|^2
			\longrightarrow0.
		\end{aligned}
		\]
		In particular, \(\|M_pf_n\|\to|p(s)|\).
		
		Now take \(x_n=(0,f_n)\). Then \(\{x_n\}\) is a weakly null
		sequence of unit vectors in \(\mathcal E\), and
		\[
		T_0x_n=(M_bf_n,-M_af_n),\qquad
		T_0^2x_n=(0,M_qf_n).
		\]
		It follows that
		\[
		\|T_0x_n\|^2
		=\|M_bf_n\|^2+\|M_af_n\|^2
		\longrightarrow |b(s)|^2+|a(s)|^2
		\]
		and
		\[
		\|T_0^2x_n\|=\|M_qf_n\|\longrightarrow |q(s)|.
		\]
		Applying \((*)\), we conclude that
		\[
		|b(s)|^2+|a(s)|^2\le k^2|q(s)|,\qquad s\in\Lambda.
		\]
		Since \(q(s)\ne0\) throughout \(\Lambda\), this implies
		\[
		\frac{|b(s)|^2}{|q(s)|}\le k^2,\qquad s\in\Lambda.
		\]
		On the other hand,
		\[
		\frac{|b(s)|^2}{|q(s)|}
		=\frac{|1-s|^4|1+s|^2}{|1-s|^3|1+s|^3}
		=\frac{|1-s|}{|1+s|},
		\]
		which tends to infinity as \(s\to-1\) within \(\Lambda\).
		This contradiction proves that \(T_0\), and hence \(T\), is not
		similar to the sum of a subnormal operator and a trace-class operator.
	\end{proof}

	\begin{example}\label{tuilun}
		Let \(S\) be a subnormal operator and let \(K\in\mathcal C_2(\mathcal H)\). If there exists \(X\in\mathcal C_2(\mathcal H)\) such that
		\[
		SK+KS-[X,S^2]\in\mathcal C_1(\mathcal H),
		\]
		then \(S+K\) is intransitive.
	\end{example}
	
	\begin{proof}
		Set \(T=S+K\) and let \(V=e^{X}\). Since \(X\in\mathcal C_2(\mathcal H)\), we have \(X^2\in\mathcal C_1(\mathcal H)\), and hence
		\[
		V=I+X+R_1,\qquad
		V^{-1}=I-X+R_2,
		\]
		where \(R_1,R_2\in\mathcal C_1(\mathcal H)\). It follows that
		\[
		VS^2V^{-1}=S^2+[X,S^2]+R_3,
		\]
		where \(R_3\in\mathcal C_1(\mathcal H)\).
		
		On the other hand, a direct calculation gives
		\[
		T^2=S^2+SK+KS+K^2.
		\]
		Since \(K\in\mathcal C_2(\mathcal H)\), we have \(K^2\in\mathcal C_1(\mathcal H)\). Together with the hypothesis
		\[
		SK+KS-[X,S^2]\in\mathcal C_1(\mathcal H),
		\]
		this gives
		\[
		T^2-VS^2V^{-1}\in\mathcal C_1(\mathcal H).
		\]
		Therefore there exists \(J\in\mathcal C_1(\mathcal H)\) such that
		\[
		T^2=VS^2V^{-1}+J.
		\]
		It follows that
		\[
		(V^{-1}TV)^2
		=V^{-1}T^2V
		=V^{-1}\bigl(VS^2V^{-1}+J\bigr)V
		=S^2+J_1,
		\]
		where \(J_1=V^{-1}JV\in\mathcal C_1(\mathcal H)\).
		
		Since \(S\) is subnormal, there exists a normal operator \(N\) such that \(S=N|_{\mathcal H}\), and hence
		$
		S^2=N^2|_{\mathcal H}
		$.
		Since \(N^2\) is also normal, \(S^2\) is subnormal. Thus
		\[
		(V^{-1}TV)^2=S^2+J_1,
		\]
		and Corollary~\ref{tuilun2} shows that \(V^{-1}TV\) is intransitive. Similarity preserves transitivity, so \(T=S+K\) is also intransitive.
	\end{proof}

		\section{Declaration of generative AI and AI-assisted technologies in the manuscript preparation process}

We used ChatGPT (OpenAI) to discuss and develop mathematical arguments
and to improve the writing. We carefully reviewed every suggestion
made by ChatGPT and independently checked the mathematical content.
We take full responsibility for the final manuscript.

	\printbibliography 

@misc{guo2026invariant,
	author        = {Guo, K. and Jiang, C. and Wang, P. and Zhu, Z.},
	title         = {Invariant subspace problem for trace-class perturbations of subnormal operators},
	year          = {2026},
	eprint        = {2611.28933},
	archivePrefix = {arXiv},
	primaryClass  = {math.FA},
	doi           = {10.48550/arXiv.2611.28933},
	url           = {https://arxiv.org/abs/2611.28933}
}

@article{eschmeier2002invariant,
	author    = {Eschmeier, J. and Prunaru, B.},
	title     = {Invariant subspaces and localizable spectrum},
	journal   = {Integral Equations and Operator Theory},
	year      = {2002},
	volume    = {42},
	number    = {4},
	pages     = {461--471},
	publisher = {Springer},
	doi = {10.1007/BF01270923}
}

@article{HonaryMoradi2008,
	author  = {Honary, T. G. and Moradi, S.},
	title   = {Uniform approximation by polynomial, rational and analytic functions},
	journal = {Bulletin of the Australian Mathematical Society},
	year    = {2008},
	volume  = {77},
	number  = {3},
	pages   = {387--399},
	doi     = {10.1017/S0004972708000464}
}

@article{Yoo2016,
	author  = {Yoo, J.-K.},
	title   = {The spectral mapping theorem for localizable spectrum},
	journal = {Far East Journal of Mathematical Sciences},
	year    = {2016},
	volume  = {100},
	number  = {3},
	pages   = {491--504},
	doi     = {10.17654/MS100030491}
}

@article{Aiena2005,
	author  = {Aiena, P.},
	title   = {Classes of operators satisfying {$a$}-{Weyl}'s theorem},
	journal = {Studia Mathematica},
	year    = {2005},
	volume  = {169},
	number  = {2},
	pages   = {105--122},
	doi     = {10.4064/sm169-2-1}
}

@article{Lomonosov1973,
	author  = {Lomonosov, V. I.},
	title   = {Invariant subspaces for the family of operators which commute
	with a completely continuous operator},
	journal = {Functional Analysis and Its Applications},
	year    = {1973},
	volume  = {7},
	number  = {3},
	pages   = {213--214},
	doi     = {10.1007/BF01080698}
}

@book{Tolsa2014,
	author    = {Tolsa, X.},
	title     = {Analytic Capacity, the {Cauchy} Transform, and
	Non-homogeneous {Calder{\'o}n--Zygmund} Theory},
	series    = {Progress in Mathematics},
	volume    = {307},
	publisher = {Birkh{\"a}user},
	address   = {Cham},
	year      = {2014},
	doi       = {10.1007/978-3-319-00596-6}
}

@book{Simon2005TraceIdeals,
	author    = {Simon, B.},
	title     = {Trace Ideals and Their Applications},
	edition   = {2},
	series    = {Mathematical Surveys and Monographs},
	volume    = {120},
	publisher = {American Mathematical Society},
	address   = {Providence, RI},
	year      = {2005},
	doi       = {10.1090/surv/120}
}

@book{Conway2000OperatorTheory,
	author    = {Conway, J. B.},
	title     = {A Course in Operator Theory},
	series    = {Graduate Studies in Mathematics},
	volume    = {21},
	publisher = {American Mathematical Society},
	address   = {Providence, RI},
	year      = {2000},
	doi       = {10.1090/gsm/021}
}

@misc{Schnaubelt2025SpectralTheory,
	author       = {Schnaubelt, R.},
	title        = {Spectral Theory},
	note         = {Lecture notes, Karlsruhe Institute of Technology},
	year         = {2025},
	url          = {https://iana.math.kit.edu/downloads/iana3/schnaubelt/Skripten/st-skript.pdf}
}

@article{GrivauxMatheron2022,
	author  = {Grivaux, S. and Matheron, {\'E}.},
	title   = {Local Spectral Properties of Typical Contractions on {$\ell_p$}-Spaces},
	journal = {Analysis Mathematica},
	year    = {2022},
	volume  = {48},
	number  = {3},
	pages   = {755--778},
	doi     = {10.1007/s10476-022-0168-0}
}

@article{Vasilescu2009,
	author  = {Vasilescu, F.-H.},
	title   = {Subnormality and moment problems},
	journal = {Extracta Mathematicae},
	year    = {2009},
	volume  = {24},
	number  = {2},
	pages   = {167--186},
	url     = {https://matematicas.unex.es/~extracta/Vol-24-2/24b2Vasilescu.pdf}
}

@article{Halmos1970TenProblems,
	author  = {Halmos, P. R.},
	title   = {Ten problems in {Hilbert} space},
	journal = {Bulletin of the American Mathematical Society},
	year    = {1970},
	volume  = {76},
	number  = {5},
	pages   = {887--933},
	doi     = {10.1090/S0002-9904-1970-12502-2}
}

@article{Olin1976,
	author  = {Olin, R. F.},
	title   = {Functional relationships between a subnormal operator
	and its minimal normal extension},
	journal = {Pacific Journal of Mathematics},
	volume  = {63},
	number  = {1},
	pages   = {221--229},
	year    = {1976},
	doi     = {10.2140/pjm.1976.63.221}
}

@book{Rudin1987,
	author    = {Rudin, W.},
	title     = {Real and Complex Analysis},
	edition   = {3},
	publisher = {McGraw-Hill},
	address   = {New York},
	year      = {1987}
}

@article{Brown1978Subnormal,
	
	author  = {Brown, S. W.},
	
	title   = {Some invariant subspaces for subnormal operators},
	
	journal = {Integral Equations and Operator Theory},
	
	year    = {1978},
	
	volume  = {1},
	
	number  = {3},
	
	pages   = {310--333},
	
	doi     = {10.1007/BF01682842}
	
}

@article{Prunaru1994,
	author  = {Prunaru, B.},
	title   = {A structure theorem for singly generated dual uniform algebras},
	journal = {Indiana University Mathematics Journal},
	year    = {1994},
	volume  = {43},
	number  = {3},
	pages   = {729--736},
	doi     = {10.1512/iumj.1994.43.43031}
}

@inproceedings{Tolsa2006,
	author    = {Tolsa, X.},
	title     = {Analytic capacity, rectifiability, and the {Cauchy} integral},
	booktitle = {Proceedings of the International Congress of Mathematicians,
	Madrid, August 22--30, 2006},
	volume    = {II},
	pages     = {1505--1527},
	publisher = {European Mathematical Society},
	address   = {Z{\"u}rich},
	year      = {2006},
	doi       = {10.4171/022-2/71}
}
	\end{document}